\documentclass[11pt]{amsart}
\usepackage[margin=1.4in]{geometry}
\usepackage{amssymb}
\usepackage{microtype}
\usepackage[hidelinks]{hyperref}

\numberwithin{equation}{section}
\newtheorem{theorem}{Theorem}[section]
\newtheorem{lemma}[theorem]{Lemma}
\newtheorem{proposition}[theorem]{Proposition}

\theoremstyle{remark}

\newcommand{\arxiv}[1]{\href{https://arxiv.org/abs/#1}{arXiv:#1}}
\newcommand{\Ric}{\operatorname{Ric}}

\newcommand{\dV}{\,\mathrm{d}V_g}

\newcommand{\R}{\mathbb R}

\newcommand{\dv}{\dV}
\newcommand{\arx}[1]{\arxiv{#1}}
\newcommand{\sph}{\mathbb S}
\DeclareMathOperator{\vol}{vol}
\DeclareMathOperator{\diver}{div}
\DeclareMathOperator{\supp}{supp}

\allowdisplaybreaks[1]
\title[The singular stable Bernstein problem in $\mathbb{R}^{n+1}$ for $3\leq n\leq 5$]{The singular stable Bernstein problem in $\mathbb{R}^{n+1}$ for $3\leq n\leq 5$}
\author{Han Hong}
\address{Department of Mathematics and Statistics, Beijing Jiaotong
	University, Beijing 100044, China}
\email{hanhong@bjtu.edu.cn}
\author{Gaoming Wang}
\address{Beijing Institute of Mathematical Sciences and Applications,
	Beijing 101408, China}
\email{wanggaoming@bimsa.cn}
\hypersetup{pdfauthor={Han Hong and Gaoming Wang},
	pdfkeywords={stable minimal hypersurfaces, singular stable Bernstein problem, volume growth},
	pdftitle={The singular stable Bernstein problem in R\string^(n+1) for 3 <= n <= 5}}
\date{}
\begin{document}
	\begin{abstract}
		Let $3\le n\le5$. We prove that a connected two-sided stable minimal
		immersion $M^n\to\R^{n+1}\setminus\{0\}$ that is complete away from the
		origin is an isometry onto $P\setminus\{0\}$ for some affine hyperplane $P$.  A weighted Liouville theorem singles out the unique
		exterior component of infinite volume. A radial flux estimate then
		converts the area bound for one component of a warped $\mu$-bubble
		into Euclidean volume growth.
	\end{abstract}
	\maketitle
	
	\section{Introduction}
	
	Bernstein's theorem \cite{Bern} states that every entire minimal graph
	in $\R^3$ is a plane. An entire minimal graph is complete and stable.
	Indeed, the vertical component of its upward unit normal is a positive
	Jacobi function. How much of Bernstein's conclusion follows from
	completeness and stability alone? The stable Bernstein problem
	\cite[Problem 102]{Yau} asks in which dimensions every complete,
	two-sided stable minimal immersion $M^n\to\R^{n+1}$ is flat.
	
	For surfaces, do Carmo and Peng \cite{dCP}, Fischer-Colbrie and Schoen
	\cite{FCS}, and Pogorelov \cite{Pog} independently proved that the
	plane is the only possibility. In higher dimensions, Simons' identity
	\cite{Simons} relates the Laplacian of the second fundamental form to
	the curvature of the hypersurface. Schoen, Simon and Yau \cite{SSY}
	combined this identity with stability to prove curvature estimates
	that imply flatness for $n\le5$ under Euclidean volume growth.
	
	The difficulty is to get rid of the volume bound. Chodosh and
	Li first settled the case $n=3$ by studying the level sets of a Green
	function \cite{CLGreen}. Their second proof \cite{CL} derived cubic
	volume growth from the Gulliver--Lawson conformal change and warped
	$\mu$-bubbles. See \cite{CCMMR,CMR,HW,Lynch} for other proofs in
	dimension three. Chodosh, Li, Minter and Stryker \cite{CLMS} used
	spectral bi-Ricci curvature to extend the $\mu$-bubble method to $n=4$.
	Mazet \cite{Maz} proved the case $n=5$ using a weighted bi-Ricci
	inequality and the spectral volume comparison of Antonelli and Xu
	\cite{AX}. Lastly, Hong, Li and Wang~\cite{HLW} settled the remaining case
	$n=6$ by giving a Green function proof of the stable Bernstein
	theorem in $\R^7$.
	
	\subsection*{The singular stable Bernstein problem}
	What happens if completeness fails at a single point of the ambient
	space? One can ask whether a two-sided stable minimal immersion
	into $\R^{n+1}\setminus\{0\}$ that is complete away from the origin
	must be flat (see \cite[\S13, question (1) after
	Theorem 36]{Ch} by Chodosh). Here \emph{complete away from the origin} means that
	the image of every curve of finite induced length leaving all compact
	subsets of $M$ tends to zero. Gulliver and Lawson \cite{GL} proved
	flatness for $n=2$.
	
	The question arises naturally when one rescales a hypersurface about
	an isolated singularity. Even a scale-invariant curvature bound of the
	form $|F(x)|\,|A|(x)\le C_n$ allows curvature to blow up at the origin.
	A flatness theorem in punctured space rules out nonflat limits of such
	rescalings whenever the limit is a smooth two-sided stable immersion
	complete away from zero.
	
	There is a further difficulty for immersions. Completeness away from
	zero specifies where a finite-length curve can escape. It gives no
	direct control over the number of sheets near zero. For example, the
	universal cover of a punctured two-plane is stable and complete away
	from zero, yet the inverse image of every annulus centered at zero
	has infinite area. A direct application of the regularity theory of
	Minter and Xiao \cite[Theorem A]{MX} would require a local mass bound
	and proper immersion away from the singular set. We obtain the following
	classification without either assumption.
	
	\begin{samepage}
		\begin{theorem}\label{main}
			Let $3\le n\le5$ and let $F:(M^n,g)\to\R^{n+1}\setminus\{0\}$ be a smooth,
			connected, two-sided minimal immersion without boundary, with induced
			metric $g$ complete away from zero. Suppose
			\begin{equation}\label{stab}
				\int_M |A|^2 f^2\dv\le\int_M|\nabla f|^2\dv
				\qquad(f\in C^\infty_c(M)),
			\end{equation}
			where $A$ is the second fundamental form. Then $F$ is an isometry onto
			$P\setminus\{0\}$ for an affine hyperplane $P$. In particular, if
			$0\in\overline{F(M)}$, then $P$ passes through zero.
		\end{theorem}
	\end{samepage}
	
	The example of the punctured two-plane shows why the lower bound
	$n\ge3$ is needed for injectivity.
	
	\subsection*{Outline of the proof}
	On the universal cover, we prove that the complement of the closure
	of any smooth relatively compact connected domain has exactly one
	component of infinite induced volume. Its boundary is connected by
	simple connectivity. The key observation is that the region on the
	other side of this boundary has finite volume, even though it may be
	noncompact. A radial flux estimate then gives Euclidean volume growth
	from the area bound for a single component of a warped $\mu$-bubble.
	We need no a priori control on the number or topology of the
	finite-volume ends. We prove flatness by applying the
	Schoen--Simon--Yau estimate to a cutoff in the conformal metric
	(Sections~\ref{ends} and \ref{bubbles}).
	
	\subsection*{Acknowledgments}
	The first author is supported by the Fundamental Research Funds for the
	Central Universities (grant no.~YA26JBMC00040) and the National Natural
	Science Foundation of China (grant no.~12401058).
	
	\subsection*{AI disclosure}
	We used ChatGPT 6.2, 6.3 to develop and check the arguments
	in this paper. In particular, we used these tools to explore the
	weighted Liouville estimate and the use of a single boundary component
	in the volume growth argument. We also used Codex to check calculations
	and references and to draft and revise the manuscript. We take full
	responsibility for the content of the paper.
	
	\section{Exterior components of infinite volume}\label{ends}
	
	For a complete two-sided minimal hypersurface every end has infinite volume
	\cite[Lemma 1]{CSZ}. The distinction between ends and volume matters
	when a point is missing. Consider $M=\R^n\setminus\{0\}$ with $n\ge2$.
	The compact annuli $K_j=\{1/j\le |x|\le j\}$, $j\ge2$, exhaust $M$.
	For every $j$ their complements have two components,
	\[
	U_j=\{0<|x|<1/j\},\qquad V_j=\{|x|>j\}.
	\]
	Every compact subset of $M$ stays a positive distance from zero and
	is bounded. Thus a path tending to zero leaves every compact subset,
	just as a path tending to infinity does. The nested components $U_j$
	and $V_j$ describe these two ends. Yet $\vol(U_j)=|B_1^n|j^{-n}$,
	whereas $\vol(V_j)=\infty$.
	
	For our volume estimate we need only the uniqueness of the
	infinite-volume component, stated in Lemma~\ref{one}. Following
	Cao, Shen and Zhu \cite{CSZ}, we show that two such components would
	give a nonconstant harmonic function of finite Dirichlet energy.
	We first rule out such functions by a weighted Bochner argument.
	
	\subsection*{Conformal cutoffs}
	Write $r=|F|$ and $h=r^{-2}g$. We denote the gradients on $M$ with
	respect to $g$ and $h$ by $\nabla$ and $\nabla_h$, respectively.
	Since $\nabla r=F^\top/r$ and $\nabla_h f=r^2\nabla f$, we have
	\[
	|\nabla_h\log r|_h=r|\nabla\log r|_g=|\nabla r|_g
	=\frac{|F^\top|}{r}\le1.
	\]
	To prove completeness of $h$, suppose a curve $\gamma:[0,T)\to M$
	leaves every compact set and has finite $h$-length $L$.
	Writing $r_0=r(\gamma(0))$, we obtain
	\[
	\left|\log\frac{r(\gamma(t))}{r_0}\right|
	\le \int_0^t |\dot\gamma(u)|_h\,du\le L,
	\qquad r_0e^{-L}\le r(\gamma(t))\le r_0e^L .
	\]
	Since $ds_g=r\,ds_h$, the upper bound gives
	$L_g(\gamma)\le r_0e^L L<\infty$. As $\gamma$ leaves every compact
	subset of $M$, completeness away from the origin forces
	$r(\gamma(t))\to0$, contradicting the positive lower bound.
	Thus $h$ is complete.
	
	Fix $p\in M$ and set $\chi_R(x)=\zeta(d_h(p,x)/R)$, where
	$0\le\zeta\le1$ equals one on $[0,1]$, vanishes on $[2,\infty)$,
	and satisfies $|\zeta'|\le2$.
	By the Hopf--Rinow theorem, $\chi_R$ has compact support.
	The distance function is $1$-Lipschitz, so almost everywhere
	\begin{equation}\label{cut}
		0\le\chi_R\le1,\qquad r|\nabla\chi_R|_g=|\nabla_h\chi_R|_h\le 2/R .
	\end{equation}
	By minimality, the tangential position field $X=\nabla(r^2/2)$ satisfies
	\begin{equation}\label{x}
		\diver X=n,\qquad X=r\nabla r,\qquad |X|\le r .
	\end{equation}
	We use $r\chi_R$ as a test function below
	because $|\nabla(r\chi_R)|\le 1+2/R$ even near the puncture.
	
	The following lemma extends the classical Liouville theorem of Schoen
	and Yau~\cite{SY} to stable minimal hypersurfaces complete away from
	the origin. The main difficulty is that the induced metric may be
	incomplete. We overcome this by combining the standard Bochner argument
	with a weighted Hardy inequality.
	
	\begin{lemma}\label{liou}
		In every dimension $n\ge3$ under the geometric hypotheses of
		Theorem~\ref{main}, a harmonic function $u$ with
		$\int_M|\nabla u|^2\dv<\infty$ is constant.
	\end{lemma}
	\begin{proof}
		Bochner's formula and the Gauss equation give
		\[
		\tfrac12\Delta|\nabla u|^2
		=|\nabla^2u|^2-|A(\nabla u,\cdot)|^2 .
		\]
		At a regular point choose an orthonormal frame with
		$e_1=\nabla u/|\nabla u|$. Since $\sum_{i>1}u_{ii}=-u_{11}$
		and $e_i(|\nabla u|)=u_{1i}$, we have
		\[
		|\nabla^2u|^2\ge \frac n{n-1}u_{11}^2+
		2\sum_{i>1}u_{1i}^2\ge\frac n{n-1}\bigl|\nabla|\nabla u|\bigr|^2 .
		\]

		For $\eta\in\mathrm{Lip}_c(M)$, multiply Bochner's formula by $\eta^2$
		and integrate by parts. Using $|A(\nabla u,\cdot)|^2\le |A|^2|\nabla u|^2$
		and stability with test function $\eta|\nabla u|$, we obtain
		\[
		\begin{aligned}
			&\frac n{n-1}\int\eta^2\bigl|\nabla|\nabla u|\bigr|^2\dv
			+\int\eta\langle\nabla\eta,\nabla|\nabla u|^2\rangle\dv\\
			&\quad\le\int\eta^2|A|^2|\nabla u|^2\dv
			\le\int\bigl|\nabla(\eta|\nabla u|)\bigr|^2\dv\\
			&\quad=\int\eta^2\bigl|\nabla|\nabla u|\bigr|^2\dv
			+\int\eta\langle\nabla\eta,\nabla|\nabla u|^2\rangle\dv
			+\int|\nabla u|^2|\nabla\eta|^2\dv .
		\end{aligned}
		\]
		Cancelling the mixed terms and collecting terms gives
		\begin{equation}\label{boch}
			\frac1{n-1}\int\eta^2\bigl|\nabla|\nabla u|\bigr|^2\dv
			\le\int|\nabla u|^2|\nabla\eta|^2\dv .
		\end{equation}
		Taking $\eta=r\chi_R$, we have $|\nabla\eta|\le1+2/R$.
		Thus \eqref{cut} and Fatou's lemma give
		\[
		\int r^2\bigl|\nabla|\nabla u|\bigr|^2\dv
		\le(n-1)\int|\nabla u|^2\dv.
		\]
		For $v\in\mathrm{Lip}_c(M)$, integration by parts, \eqref{x}, and the
		Cauchy--Schwarz inequality give
		\[
		\begin{aligned}
			n\|v\|_2^2
			&=\int v^2\diver X\dv
			=-2\int v\langle X,\nabla v\rangle\dv\\
			&\le 2\int |v|\,r|\nabla v|\dv
			\le 2\|v\|_2\|r\nabla v\|_2 .
		\end{aligned}
		\]
		Dividing by $\|v\|_2$ when $v\not\equiv0$ gives the weighted Hardy inequality
		\begin{equation}\label{hardy}
			n\|v\|_2\le 2\|r\nabla v\|_2
			\qquad (v\in\mathrm{Lip}_c(M)),
		\end{equation}
		which also holds for $v\equiv0$.
		Taking $v=\chi_R|\nabla u|$ and using the product rule, the Minkowski
		inequality, and \eqref{cut}, we obtain
		\[
		\begin{aligned}
			\frac n2\bigl\|\chi_R|\nabla u|\bigr\|_2
			&\le \bigl\|r\nabla(\chi_R|\nabla u|)\bigr\|_2\\
			&\le \bigl\|r\chi_R\nabla|\nabla u|\bigr\|_2
			+\bigl\|r|\nabla u|\nabla\chi_R\bigr\|_2\\
			&\le \bigl\|r\nabla|\nabla u|\bigr\|_2
			+\frac2R\|\nabla u\|_2 .
		\end{aligned}
		\]
		Since $0\le\chi_R\le1$ and $\chi_R\to1$ pointwise, the dominated
		convergence theorem gives $\|\chi_R|\nabla u|\|_2\to\|\nabla u\|_2$.
		Letting $R\to\infty$
		and then squaring, we conclude that
		\[
		\frac{n^2}4\int|\nabla u|^2\dv
		\le\int r^2\bigl|\nabla|\nabla u|\bigr|^2\dv
		\le(n-1)\int|\nabla u|^2\dv .
		\]
		Since $n^2/4-(n-1)=(n-2)^2/4>0$, we have $\nabla u\equiv0$.
	\end{proof}
	
	\begin{lemma}\label{one}
		For every connected smooth domain $U\Subset M$, exactly one component of
		$M\setminus\overline U$ has infinite $g$-volume.
	\end{lemma}
	\begin{proof}
		If $\vol_g(M)<\infty$, applying the weighted Hardy inequality
		\eqref{hardy} to $v=\chi_R$ and using \eqref{cut} gives
		\[
		n\|\chi_R\|_2\le 2\|r\nabla\chi_R\|_2
		\le \frac{4}{R}\vol_g(M)^{1/2}\longrightarrow0 .
		\]
		On the other hand, $\chi_R\to1$ pointwise, so the dominated convergence theorem gives
		$\|\chi_R\|_2\to\vol_g(M)^{1/2}>0$. Thus $\vol_g(M)=\infty$.
		Since $\partial U$ is smooth and compact,
		there are only finitely many exterior components. Thus at least one
		has infinite volume.
		
		Suppose two components $E_0,E_1$ have infinite volume. We adapt the
		construction of Cao, Shen and Zhu~\cite[Theorem~2]{CSZ} to the possibly
		incomplete metric $g$. Choose a smooth $f:M\to[0,1]$ with compactly
		supported gradient such that $f=i$ on $E_i$ outside a compact set,
		$i=0,1$. On a smooth exhaustion $\Omega_j\Subset M$, let $u_j$ be
		harmonic in $\Omega_j$ with boundary values $f$. By the maximum
		principle and the Dirichlet principle,
		\[
		0\le u_j\le1,\qquad
		\int_{\Omega_j}|\nabla u_j|^2\dv\le\int_M|\nabla f|^2\dv<\infty .
		\]
		By interior estimates, a subsequence converges smoothly on compact
		sets to a harmonic function $u$ of finite energy. Since $u_j-f$
		vanishes on $\partial\Omega_j$, the Michael--Simon Sobolev inequality
		\cite{MS} gives, for $p=2n/(n-2)$,
		\[
		\|u_j-f\|_{L^p(\Omega_j)}
		\le C_n\|\nabla(u_j-f)\|_{L^2(\Omega_j)}
		\le 2C_n\|\nabla f\|_{L^2(M)} .
		\]
		Fatou's lemma gives $u-f\in L^p(M)$. By Lemma~\ref{liou}, $u\equiv c$.
		Since each $E_i$ has infinite volume and $f=i$ there outside a
		compact set, integrability forces $c=i$ for both $i=0,1$, a contradiction.
	\end{proof}
	
	\section{One separator suffices in dimensions three to five}\label{bubbles}
	
	Pass to the universal cover for this section. The lifted metric $h$ is
	complete, so \eqref{cut} and the preceding proofs still apply. Moreover, \eqref{stab} lifts to the universal cover.
	
	In a simply connected manifold every exterior component of a connected
	smooth relatively compact domain has connected boundary. Otherwise one
	could cross one boundary component, travel in the exterior to a second,
	and return through the domain. This loop has intersection number
	one with the first closed hypersurface, which contradicts simple connectivity.
	
	\begin{lemma}\label{sep}
		For $3\le n\le5$ and each compact $K\subset M$, there is a
		connected smooth $W\Subset M$ containing $K$ such that the exterior
		component $E$ of infinite $g$-volume satisfies
		$\vol_h^{n-1}(\partial E)\le C_n$.
	\end{lemma}
	\begin{proof}
		Choose a connected smooth $U\Subset M$ containing $K$. Write $E_0$ for
		the exterior component of infinite volume from Lemma~\ref{one}.
		Its boundary is connected. The component $E_0$ contains points arbitrarily
		far in $h$ from $\partial E_0$, since the closed $h$-neighborhood of
		any finite radius of the compact boundary is compact and has finite
		$g$-volume.
		We recall the warped $\mu$-bubble estimates in each dimension.
		In dimensions three and four we construct a collar of $\partial E_0$
		in $\overline E_0$. In dimension five we enlarge $U$ directly.
		
		\smallskip
		\noindent\emph{Dimension three.}
		Set $b^2=1-|\nabla r|^2$. The conformal scalar curvature formula and
		$\Delta\log r=(n-2+2b^2)/r^2$ give
		\[
		R_h=-r^2|A|^2+(n-1)(n-2)+(n-1)(n+2)b^2 .
		\]
		Testing \eqref{stab} with $r^{-(n-2)/2}\zeta$ and integrating the mixed
		term using $\Delta_h\log r=nb^2$ gives
		\[
		\int|\nabla_h\zeta|^2\,dV_h\ge
		\int\left(r^2|A|^2-\frac{(n-2)^2}4-\frac{n^2-4}4 b^2\right)\zeta^2\,dV_h.
		\]
		Hence $-\Delta_h+R_h/2\ge3/4$ when $n=3$.
		This bound holds in the interior of $E_0$ with Dirichlet tests by
		extension by zero. Equivalently, the positive supersolution on $M$
		for this spectral bound restricts to the interior, as used in the
		proof of the following collar estimate.
		Apply \cite[Lemma 24]{CL} to $\overline E_0$ with $\lambda=3/4$.
		The resulting smooth collar has bounded $h$-width and each new
		boundary component has $h$-area at most $8\pi/\lambda$.
		
		\smallskip
		\noindent\emph{Dimension four.}
		The conformal bi-Ricci estimate \cite[Theorem 3.1]{CLMS} is an inequality
		on compact tests, obtained from the Gauss equation, the conformal change,
		and \eqref{stab}. It applies verbatim on the present manifold since $r>0$.
		In particular the smooth potential in that theorem satisfies
		$-\Delta_h\ge V\ge1-\lambda_{\min}(\mathrm{BiRic}_h)$, where the first
		inequality is in the sense of quadratic forms. This is the hypothesis
		on the ambient manifold in \cite[Theorem 4.1]{CLMS}.
		Use \cite[Theorems 4.1 and 5.1]{CLMS}, combined as in their Lemma 6.1,
		on a band in
		$\overline E_0$ with inner boundary $\partial E_0$ and outer boundary
		at $h$-distance greater than $10\pi$. Such a band is the component
		touching $\partial E_0$ of the intersection with a smooth compact
		neighborhood of its closed $11\pi$-neighborhood. It has an outer
		boundary because $E_0$ is unbounded in $h$. The new collar has each
		outer boundary component of $h$-volume at most $16\pi^2$.
		
		\smallskip
		\noindent\emph{Dimension five.}
		Mazet's computation \cite[Theorem 3.1]{Maz} applies for the
		same reason as in dimension four. Apply \cite[Theorem 4.1]{Maz} in the
		complete metric $h$ to $U$, with $a=11/10$, $\alpha=40/43$ and
		$\delta=3/10$. The $100\pi$-neighborhood of $U$ in $h$ has compact
		closure and hence does not cover $M$. The theorem gives a domain
		$\Omega_*$ containing $U$ in this neighborhood.
		On each component $S$ of $\partial\Omega_*$, the resulting smooth potential
		$V$ satisfies, in the induced $h$-metric,
		\[
		-\frac4{4-a}\Delta_S-V\ge0\quad\text{as a quadratic form},
		\qquad V\ge\delta/2-\alpha\lambda_{\min}(\Ric_S).
		\]
		Take a smooth positive first eigenfunction $u$ of the operator on
		the left. Its eigenvalue is nonnegative, so
		\[
		\frac4{(4-a)\alpha}\Delta_S u
		\le -\frac{V}{\alpha}u
		\le \left(\lambda_{\min}(\Ric_S)-\frac{\delta}{2\alpha}\right)u .
		\]
	The coefficient is $43/29<3/2$ and
		$\delta/(6\alpha)=43/800$.
		The comparison theorem of Antonelli and Xu \cite[Theorem 1]{AX}
		gives $\vol_h^4(S)\le (800/43)^2|\sph^4|$ as in \cite[\S5]{Maz}.
		
		\smallskip
		\noindent\emph{Conclusion.}
		For $n=3,4$, form $W$ by attaching the collar to $U$ along
		$\partial E_0$, including the common interface. For $n=5$, let $W$ be
		the component of $\Omega_*$ containing $U$. In all three cases $W$ is
		a connected smooth domain containing $K$ and is relatively compact
		by completeness of $h$ and the width bound.
		
		By Lemma~\ref{one}, exactly one component $E$ of $M\setminus\overline W$
		has infinite $g$-volume. Since $U\subset W$, we have $E\subset E_0$.
		By simple connectivity, $\partial E$ is a single component of
		$\partial W$. For $n=3,4$ it is therefore one of the outer boundary
		components of the collar, and for $n=5$ it is a component of
		$\partial\Omega_*$. In either case the estimate above gives
		$\vol_h^{n-1}(\partial E)\le C_n$.
	\end{proof}
	
	\begin{proposition}\label{growth}
		On the cover in dimensions three through five,
		$\vol_g\{r<t\}\le C_n t^n$ for every $t>0$.
	\end{proposition}
	\begin{proof}
		Fix a compact set $K$ on the cover and choose $W,E$ as in
		Lemma~\ref{sep}. The closed region $D=M\setminus E$ is the union
		of $\overline W$ and the finitely many other exterior components.
		Thus $K\subset D$, $\partial D=\partial E$ and $\vol_g(D)<\infty$
		by Lemma~\ref{one}, although $D$ need not be compact.
		For $t>0$ use the locally Lipschitz field
		$Y=X/\max\{r,t\}^n$. Almost everywhere,
		\[
		\diver Y=
		\begin{cases} n/t^n & r<t,\\
			nr^{-n}(1-|\nabla r|^2)& r>t .
		\end{cases}
		\]
		By \eqref{x}, $\Delta r^2=2n$, so $r^2-t^2$ is nonconstant.
		Since it is real analytic, its zero set $\{r=t\}$ has zero $g$-volume.
		Since $\chi_R Y$ has compact support, the divergence theorem gives
		\[
		\int_D \chi_R\diver Y\dv
		=\int_{\partial E}\chi_R\langle Y,\nu_D\rangle\,dA_g
		-\int_D\langle\nabla\chi_R,Y\rangle\dv ,
		\]
		where $\nu_D$ is the outward unit conormal of $D$. Using $|Y|\le r/t^n$,
		\eqref{cut} and $\vol_g(D)<\infty$, we obtain
		\[
		\left|\int_D\langle\nabla\chi_R,Y\rangle\dv\right|
		\le \frac1{t^n}\int_D r|\nabla\chi_R|\dv
		\le \frac{2\vol_g(D)}{Rt^n}\longrightarrow0 .
		\]
		Since $0\le\diver Y\le n/t^n$ and $\partial E$ is compact, we can
		let $R\to\infty$ by the dominated convergence theorem.
		Using $|Y|\le r^{1-n}$
		on $\partial E$ gives
		\[
		\frac n{t^n}\vol_g(K\cap\{r<t\})
		\le\int_D\diver Y\dv\le\int_{\partial E}r^{1-n}\,dA_g
		=\vol_h^{n-1}(\partial E)\le C_n.
		\]
		Since $C_n$ does not depend on $K$, exhausting by compact $K$ proves the proposition.
	\end{proof}
	
	\begin{proof}[Proof of Theorem~\ref{main}]
		We first work on the universal cover, where Proposition~\ref{growth}
		gives Euclidean volume growth. For every nonnegative
		$\eta\in\mathrm{Lip}_c(M)$ we use the curvature estimate
		\begin{equation}\label{critical-curvature}
			\int_M |A|^n\eta^n\dv\le C_n\int_M|\nabla\eta|^n\dv .
		\end{equation}
		
		For $n=4,5$, \eqref{critical-curvature} follows from Schoen, Simon
		and Yau~\cite[Theorem~1]{SSY} with $p=n$ by smooth approximation.
		For $n=3$, we use Chodosh and Li~\cite[Proposition~D.1]{CLGreen}.
		Although their statement assumes completeness, their proof applies
		here since all test functions have compact support.
		
		Take $\eta=\chi_R$ in \eqref{critical-curvature}, with $R$ a positive integer.
		For $x\in\supp\chi_R$, let $\gamma$ be a minimizing $h$-geodesic from
		$p$ to $x$. Since $|\nabla_h\log r|_h\le1$, we have
		\[
		\left|\log\frac{r(x)}{r(p)}\right|
		\le \int_\gamma |\nabla_h\log r|_h\,ds_h
		\le d_h(p,x)\le2R .
		\]
		Up to its bounding level sets, the resulting annulus is the union of
		$4R$ shells.
		For each integer $k$, Proposition~\ref{growth} gives
		\[
		\int_{\{e^kr(p)\le r<e^{k+1}r(p)\}}r^{-n}\dv
		\le\frac{\vol_g\{r<e^{k+1}r(p)\}}{(e^kr(p))^n}
		\le C_ne^n .
		\]
		The bounding level sets have zero volume as in Proposition~\ref{growth}.
		Since $|\nabla\chi_R|\le2/(Rr)$, summing from $k=-2R$ to $2R-1$ gives
		\[
		\int |A|^n\chi_R^n\dv
		\le C_n\int|\nabla\chi_R|^n\dv
		\le \frac{C_n}{R^n}\int_{\supp\chi_R}r^{-n}\dv
		\le C_n R^{1-n}.
		\]
		As $R\to\infty$, $\chi_R\to1$ pointwise and the right side tends to
		zero. Fatou's lemma gives $\int |A|^n\dv=0$. Thus $A$ vanishes on the
		universal cover and hence on the original hypersurface.
		
		Since $A\equiv0$, the unit normal is constant and $F$ is a local
		isometry into $P\setminus\{0\}$ for some affine hyperplane $P$.
		Completeness away from the origin ensures that every finite-length
		path in $P\setminus\{0\}$ lifts from any prescribed preimage of its
		initial point. Indeed, a lift that could not be continued would leave
		every compact subset of $M$ in finite length, forcing its image to
		approach zero. Thus $F$ is a covering of $P\setminus\{0\}$, which is
		simply connected for $n\ge3$. Hence $F$ is an isometry.
	\end{proof}

\end{document}